\documentclass[11pt,a4paper,reqno]{amsart}
\usepackage[T1]{fontenc}
\usepackage[utf8]{inputenc}
\usepackage[margin=2.7cm]{geometry}
\usepackage{amssymb,mathtools}
\usepackage[numbers,sort&compress]{natbib}
\usepackage[colorlinks=true,linkcolor=blue,citecolor=blue,urlcolor=blue]{hyperref}

\numberwithin{equation}{section}
\theoremstyle{plain}
\newtheorem{theorem}{Theorem}
\newtheorem{proposition}{Proposition}
\newtheorem{lemma}{Lemma}

\theoremstyle{definition}
\newtheorem{example}{Example}
\theoremstyle{remark}
\newtheorem{remark}{Remark}

\newcommand{\R}{\mathbb R}
\newcommand{\ip}[2]{\langle #1,#2\rangle}
\newcommand{\B}{\mathcal B}
\newcommand{\D}{\mathcal D}

\allowdisplaybreaks[2]

\begin{document}

\title[Cylindrical Landsberg metrics and Ricci-flat conic unicorns]%
{Cylindrically symmetric Landsberg metrics and\\ Ricci-flat conic unicorns}

\author[N. Ch\'avez]{Newton Ch\'avez}
\address{ILACVN--CICN, Universidade Federal da Integra\c{c}\~ao Latino-Americana,
Itaipu Parquetec, Foz do Igua\c{c}u, PR, Brazil}
\email{nmayer159@gmail.com}
\thanks{Corresponding author: Newton Ch\'avez.}

\author[V. Le\'on]{V\'ictor Le\'on}
\address{ILACVN--CICN, Universidade Federal da Integra\c{c}\~ao Latino-Americana,
Itaipu Parquetec, Foz do Igua\c{c}u, PR, Brazil}
\email{vicaml19@gmail.com}

\author[D. Lujerio]{Dik Lujerio}
\address{Departamento Acad\'emico de Matem\'atica, Facultad de Ciencias,
Universidad Nacional Santiago Ant\'unez de Mayolo, Huaraz, Peru}
\email{dlujeriog@unasam.edu.pe}


\begin{abstract}
In this paper, we study the Landsberg and Ricci curvatures of
cylindrically symmetric Finsler metrics defined by a smooth
function of all four invariant variables.
We derive six scalar equations for the Landsberg condition and
give an expression for the Ricci scalar in terms of the canonical
spray functions. We then obtain a system of seven equations
characterizing Ricci-flat Landsberg metrics in this class.
As an application, we extend a known conic warped Landsberg metric
by a homogeneous product depending on an arbitrary smooth function
$\chi$, obtain strongly convex conic metrics, and determine exactly
when they are Ricci-flat. The Ricci-flat members have vanishing
flag curvature and are not Berwaldian. We give two explicit
families of conic unicorns.
In dimension four, being Landsberg and Ricci-flat, these positive
definite conic metrics satisfy the Landsberg reduction of the Finsler
gravitational vacuum equation.
\end{abstract}

\maketitle

\section{Introduction}

In the study of Finsler metrics, the relation between Berwald
and Landsberg metrics remains an important open problem.
A Finsler metric is called Berwaldian if its Berwald
curvature vanishes, and it is called Landsbergian if
its Landsberg curvature vanishes. Every Berwald metric
is a Landsberg metric. The converse question for metrics
regular on the full slit tangent bundle is known as
the unicorn problem \cite{Bao2007,BaoChernShen2000}.

Without the regularity condition on the full slit tangent
bundle, non-Berwaldian Landsberg metrics are known.
Examples were constructed by Asanov and Shen
\cite{Asanov2006,Shen2009}, and further explicit
families were obtained by Elgendi
\cite{Elgendi2021,Elgendi2026General}.
Some geometric properties of their sprays were studied
in \cite{ElgendiMuzsnay2025}. In this paper, a conic
unicorn means a strongly convex conic Landsberg metric
which is not of Berwald type.

These metrics are also of interest in Finsler gravity.
Rutz \cite{Rutz1993} proposed a generalization of the
vacuum condition $\operatorname{Ric}=0$, while Pfeifer
and Wohlfarth \cite{PfeiferWohlfarth2012} obtained a
vacuum field equation from a variational principle;
see also \cite{HohmannPfeiferVoicu2019}.
For a Landsberg metric the mean Landsberg tensor
vanishes, and in dimension four the latter equation
reduces to
\begin{equation}\label{eq:vacuum-expression}
 \operatorname{Ric}
   -\frac{F^2}{3}g^{AB}\operatorname{Ric}_{AB}=0,
 \qquad
 \operatorname{Ric}_{AB}
   =\frac12\frac{\partial^2\operatorname{Ric}}
                         {\partial y^A\partial y^B}.
\end{equation}
Here $g^{AB}$ is the inverse fundamental tensor and
$\operatorname{Ric}$ is the degree-two trace of the
Riemann curvature. In particular, every Ricci-flat
Landsberg metric satisfies \eqref{eq:vacuum-expression}.
Cosmological unicorn solutions were constructed by
Heefer, Pfeifer, Reggio and Fuster
\cite{HeeferEtAl2023}, and further explicit unicorn
solutions were obtained by Elgendi
\cite{Elgendi2026Spherical}.

On the other hand, cylindrically symmetric Finsler
metrics admit an invariant description in four scalar
variables. Curvature conditions for this class and
for related warped product metrics have been studied
in \cite{Solorzano2022,MarcalShen2023,SolorzanoLeon2023,
SolorzanoEtAl2026,GeneralizedWarped2026}.
Non-Berwaldian Landsberg warped product metrics with zero
flag curvature were characterized by Zheng \cite{Zheng2024},
and spherically symmetric Landsberg metrics with vanishing
Ricci scalar by Elgendi \cite{Elgendi2026Spherical}.
The seed metric used below is one of Zheng's metrics, and
its Ricci-flat members belong to Elgendi's family; the
precise relation is given in Remark~\ref{rem:known-seed}.
The components of the Landsberg tensor of a cylindrically
symmetric metric were computed in
\cite[Theorem~4]{GeneralizedWarped2026}.
Here we retain the dependence on all four invariant
variables, reduce those components to six scalar equations,
compute the Ricci scalar, and study the Ricci-flat
Landsberg equations.

Let $I\subset\R$ be an open interval and let
\[
 M=I\times\{\bar x\in\R^n:r_0<|\bar x|<r_1\},
 \qquad n\geq3,\qquad m=\dim M=n+1,
\]
where $0\leq r_0<r_1\leq\infty$ and $r=|\bar x|>0$.
Write $t=x^0$, $x=(t,\bar x)$ and $y=(y^0,\bar y)$.
We introduce
\begin{equation}\label{eq:metric-form}
 F=u\phi(t,r,s,z),\quad
 u=|\bar y|,\quad
 s=\frac{\langle\bar x,\bar y\rangle}{u},\quad
 z=\frac{y^0}{u},\quad d=\sqrt{r^2-s^2}.
\end{equation}
The metric is cylindrically symmetric if
\begin{equation}\label{eq:invariance}
 F\bigl((t,O\bar x),(y^0,O\bar y)\bigr)
       =F\bigl((t,\bar x),(y^0,\bar y)\bigr),
       \qquad O\in O(n).
\end{equation}
For the construction below, introduce the radial and angular
velocity variables
\begin{equation}\label{eq:radial-angular}
 \rho=\frac{\langle\bar x,\bar y\rangle}{r}=\frac{us}{r},
 \qquad q=\frac{\sqrt{u^2-\rho^2}}r=\frac{ud}{r^2}.
\end{equation}
In polar base coordinates $\bar x=r\omega$,
$\omega\in\mathbb S^{n-1}$, these are
$\rho=\dot r$ and $q=|\dot\omega|_{\mathbb S^{n-1}}$.
We shall use the auxiliary function $J:\R\to(0,\infty)$ given by
\begin{equation}\label{eq:J}
 J(w)=\sqrt{(w+1)^2+1}\,\exp[\arctan(w+1)].
\end{equation}
The function $J$ occurs in the conic warped construction
in \cite{GeneralizedWarped2026}. It is the case $a=-1$ of
the functions in \cite[Theorem~1.1]{Zheng2024}, and related
functions appear in \cite{Shen2009,Elgendi2021}.

Motivated by these results, in this paper we derive
the scalar equations characterizing cylindrically
symmetric metrics with vanishing Landsberg and Ricci
curvatures; see Theorem~\ref{thm:ricci-flat-system}.
As an application, we construct a family of conic
unicorns. The construction uses the function $J$ in
\eqref{eq:J} and a homogeneous extension in the
radial variable. We prove the following theorem.

\begin{theorem}\label{thm:construction}
Let $M$ be as above, with $n\geq3$.
Let $f:I\to(0,\infty)$ and $\chi:\R\to(0,\infty)$
be smooth functions. Assume that
\begin{equation}\label{eq:chi}
 \chi''(v)>0,\qquad \chi(v)-v\chi'(v)>0
       \quad\hbox{for every }v\in\R.
\end{equation}
Let $\rho,q$ and $J$ be given by
\eqref{eq:radial-angular} and \eqref{eq:J}.
On the open conic domain
\begin{equation}\label{eq:cone}
 \mathcal A=\{(x,y)\in TM:q>0\}
           =\{r>0,\ u>0,\ |s|<r\},
\end{equation}
define
\begin{equation}\label{eq:construction}
 \begin{aligned}
 H(x,y)&=f(t)qJ\left(\frac{y^0}{f(t)q}\right),\\
 F(x,y)&=H(x,y)\chi\left(\frac{\rho}{H(x,y)}\right).
 \end{aligned}
\end{equation}
Then the following statements hold:
\begin{enumerate}
\item[(a)] $F$ is a cylindrically symmetric strongly convex
conic Finsler metric on $\mathcal A$, and its Landsberg
curvature vanishes.
\item[(b)] $F$ is a Berwald metric if and only if $f$
is constant on $I$.
\item[(c)] $F$ is Ricci-flat if and only if
\[
 f(t)=\sigma t+b\quad\hbox{on }I,
 \qquad \sigma\in\{-1,1\},\quad b\in\R.
\]
In this case its Riemann curvature vanishes,
its flag curvature is zero, and it is not Berwald.
\end{enumerate}
For $n=3$, the metrics in part~\textup{(c)} satisfy
the vacuum equation \eqref{eq:vacuum-expression}.
\end{theorem}

The seed metric $H$ in \eqref{eq:construction} is known:
it is one of the warped product metrics of \cite{Zheng2024},
and for $f(t)=\sigma t+b$ it is one of the spherically
symmetric Ricci-flat unicorns of \cite{Elgendi2026Spherical};
see Remark~\ref{rem:known-seed}. The new part of
Theorem~\ref{thm:construction} is the extension by an
arbitrary function $\chi$. It gives cylindrically symmetric
metrics depending on all four invariant variables, with the
same spray for every $\chi$. Unlike $H$, these metrics depend
on two independent one-forms; see Remark~\ref{rem:two-forms}.

Writing $F$ in the form \eqref{eq:metric-form},
its defining function is given below, with $f=f(t)$:
\begin{equation}\label{eq:family-function}
 \phi=h_0\chi\left(\frac{s}{rh_0}\right),\qquad
 h_0=\frac{fd}{r^2}J\left(\frac{zr^2}{fd}\right).
\end{equation}

In particular, taking $f(t)=t$ on $I\subset(0,\infty)$
gives a Ricci-flat conic unicorn for every $\chi$ satisfying
\eqref{eq:chi}. For the explicit examples, we shall use
\begin{align}
 \chi_{\varepsilon,\mu}(v)
   &=\sqrt{1+v^2}+\varepsilon\sqrt{1+\mu v^2},
       &&\varepsilon\geq0,\quad\mu>0,
       \label{eq:chi-explicit}\\
 \chi_\kappa(v)
   &=\kappa+\tfrac12v\arctan v,
       &&\kappa>\tfrac12.\label{eq:chi-atan}
\end{align}
The corresponding metrics are
\begin{align}
 F_{\varepsilon,\mu}
   &=\sqrt{H^2+\rho^2}
       +\varepsilon\sqrt{H^2+\mu\rho^2},
       \label{eq:explicit-family}\\
 F_\kappa
   &=\kappa H+\tfrac{\rho}{2}\arctan(\rho/H).
       \label{eq:atan-family}
\end{align}

In Section~\ref{sec:prelim} we give some preliminaries
and obtain the scalar Landsberg equations. In
Section~\ref{sec:reduced-ricci} we compute the Ricci
scalar and give the system characterizing Ricci-flat
Landsberg metrics. The construction and its Ricci-flat
condition are proved in Section~\ref{sec:construction}.
The explicit conic unicorns are given in
Section~\ref{sec:examples}. The tensor component
calculation and the proof of Theorem~\ref{thm:landsberg}
are given in the appendix.

\section{Cylindrically symmetric Landsberg metrics}\label{sec:prelim}

In this section, we give some notations and formulas that
will be used in the proof of our main results. Let
$TM_0=TM\setminus\{0\}$. A regular Finsler metric is smooth
on $TM_0$, positive on nonzero tangent vectors, positively
homogeneous of degree one, and has positive definite
fundamental tensor
\[
 g_{AB}=\frac12(F^2)_{y^Ay^B}.
\]
A conic Finsler metric satisfies these conditions on a
specified open conic subset $\mathcal A\subset TM_0$.
The domain is part of its definition.

Throughout our work, indices $A,B,C,D$ range from $0$ to
$n$, and $i,j,k,l$ from $1$ to $n$. Repeated indices are
summed. The symbols $|\cdot|$ and $\ip{\cdot}{\cdot}$
denote the Euclidean norm and inner product on $\R^n$.
We use $t=x^0$ when convenient in the proofs.

Put
\begin{equation}\label{eq:omega}
 \Omega=\phi-s\phi_s-z\phi_z.
\end{equation}
Let $e_i=y^i/u$. On the reduced domain, put
\begin{equation}\label{eq:angular}
 d^2=r^2-s^2,\qquad
 v_i=x^i-se_i,\qquad h_{ij}=\delta_{ij}-e_ie_j.
\end{equation}
Here $h$ is the Euclidean orthogonal projection onto
$e^\perp$, and $v$ is the projection of $\bar x$ onto
that space. In particular,
\[
 h_{ij}e_j=0,\qquad v_ie_i=0,\qquad |v|^2=d^2.
\]
These quantities are distinct from the fundamental
tensor and the angular metric of $F$.

We shall use the standard identity
\begin{equation}\label{eq:g-Hessian}
 g_y=D_yF\otimes D_yF+F D_y^2F.
\end{equation}

We next state the strong convexity criterion; compare
\cite{SolorzanoEtAl2026,GeneralizedWarped2026}. Since it is
used here on conic domains, we include the argument.
Let $n\geq3$ and let $\phi$ be a smooth function on a reduced
coordinate domain with $r>0$, $u>0$ and $|s|<r$. Then
the function \eqref{eq:metric-form} is positive and
strongly convex if and only if
\begin{equation}\label{eq:convex}
 \phi>0,\qquad \Omega>0,\qquad
 \phi_{zz}>0,\qquad \Lambda>0,
\end{equation}
where
\begin{equation}\label{eq:Lambda}
 \Lambda=\Omega\phi_{zz}
              +(r^2-s^2)(\phi_{ss}\phi_{zz}-\phi_{sz}^2).
\end{equation}
Indeed, let $\phi>0$. Since $D_yF(y)=F>0$ and
$D_y^2F(y,\cdot)=0$, identity \eqref{eq:g-Hessian} shows that
$g_y$ is positive definite if and only if $D_y^2F$ is positive
definite on one, and hence on every, complement of $\R y$.
By homogeneity we may take $u=1$. A complement of $\R y$ is
formed by the vectors $Z=(\tau,\xi v/d+\eta)$, where
$\tau,\xi\in\R$ and $\eta\in\R^n$ is orthogonal to $e$ and $v$.
Direct differentiation gives
\[
 D_y^2F(Z,Z)=\phi_{zz}\tau^2+2d\phi_{sz}\tau\xi
   +(\Omega+d^2\phi_{ss})\xi^2+\Omega|\eta|^2.
\]
The binary form in $(\tau,\xi)$ has determinant $\Lambda$, so
it is positive definite if and only if $\phi_{zz}>0$ and
$\Lambda>0$. Since $n\geq3$, nonzero vectors $\eta$ exist,
and they give the condition $\Omega>0$.

\begin{remark}
For $n=2$ the vectors $\eta$ are absent and the local
criterion is $\phi>0$, $\phi_{zz}>0$ and $\Lambda>0$.
These conditions concern the reduced domain.
Smooth extension across $u=0$ must be checked separately.
\end{remark}

The canonical spray of a cylindrically symmetric metric
has the form
\begin{equation}\label{eq:spray}
 G^0=u^2N,\qquad G^i=u^2(Ux^i+We_i).
\end{equation}
To recall the expressions for $N,U,W$ from
\cite{SolorzanoEtAl2026,GeneralizedWarped2026}, define
\begin{align}
 \varphi&=z\phi_t+\frac{s}{r}\phi_r+\phi_s,
       \label{eq:varphi}\\
 p_1&=\varphi_s-\frac2r\phi_r
     =z\phi_{ts}+\frac{s}{r}\phi_{rs}
                         +\phi_{ss}-\frac1r\phi_r,
       \label{eq:p1}\\
 p_2&=\varphi_z-2\phi_t
     =z\phi_{tz}+\frac{s}{r}\phi_{rz}
                         +\phi_{sz}-\phi_t.
       \label{eq:p2}
\end{align}

Under \eqref{eq:convex}, the coefficient functions in
\eqref{eq:spray} are given by
\begin{align}
 U&=\frac{\phi_{zz}p_1-\phi_{sz}p_2}{2\Lambda},
       \label{eq:U}\\
 \ell&=\frac{-d^2\phi_{sz}p_1
                +(\Omega+d^2\phi_{ss})p_2}{2\Lambda},
       \label{eq:ell}\\
 W&=\frac{\varphi/2-(s\phi+d^2\phi_s)U-\phi_z\ell}{\phi},
       \label{eq:W}\\
 N&=z(W+sU)+\ell.\label{eq:N}
\end{align}

We use the convention
\begin{equation}\label{eq:curvatures}
 \B^D{}_{ABC}
   =\frac{\partial^3G^D}{\partial y^A\partial y^B\partial y^C},
 \qquad
 L_{ABC}=-\frac12F F_{y^D}\B^D{}_{ABC}.
\end{equation}

\subsection{The scalar Landsberg conditions}

With $\Omega$ as in \eqref{eq:omega}, put
\begin{equation}\label{eq:weights}
 a=\phi_z,\quad b=r^2\phi_s+s\Omega,\quad
 c=\Omega+s\phi_s,
\end{equation}
and define the operator
\begin{equation}\label{eq:Psi}
 \Psi(\theta)=-s\theta_s-z\theta_z.
\end{equation}
Thus $(1+\Psi)\theta=\theta-s\theta_s-z\theta_z$. Define
\begin{align}
 \mathcal P={}&aN_{zzz}+bU_{zzz}+cW_{zzz},\label{eq:P}\\
 \mathcal Q={}&aN_{szz}+bU_{szz}+cW_{szz}+\phi_sW_{zz},
       \label{eq:Q}\\
 \mathcal R={}&aN_{ssz}+bU_{ssz}+cW_{ssz}+2\phi_sW_{sz},
       \label{eq:R}\\
 \mathcal S={}&a(1+\Psi)N_z+b(1+\Psi)U_z+c\Psi(W_z),
       \label{eq:S}\\
 \mathcal T={}&aN_{sss}+bU_{sss}+cW_{sss}+3\phi_sW_{ss},
       \label{eq:T}\\
 \mathcal V={}&a(1+\Psi)N_s+b(1+\Psi)U_s+c\Psi(W_s)
                      +\phi_s(1+\Psi)W.\label{eq:V}
\end{align}
The operators in these expressions act only on the functions
immediately following them.

The components of the Landsberg tensor of \eqref{eq:metric-form}
were computed in \cite[Theorem~4]{GeneralizedWarped2026}.
The following theorem reduces them to six scalar equations.
To keep the paper self-contained and to fix the normalization,
the components are derived again in
Appendix~\ref{app:landsberg-components}, by a different method.

\begin{theorem}\label{thm:landsberg}
Let $n\geq3$ and let $F$ be a regular or conic Finsler metric
of the form \eqref{eq:metric-form}. On
\[
 r>0,\qquad u>0,\qquad |s|<r,
\]
$F$ has vanishing Landsberg curvature if and only if
\begin{equation}\label{eq:landsberg-system}
 \mathcal P=\mathcal Q=\mathcal R
        =\mathcal S=\mathcal T=\mathcal V=0.
\end{equation}
For a regular metric on $TM\setminus\{0\}$, the conclusion
extends to the remaining directions by continuity.
\end{theorem}

\section{The cylindrical Ricci-flat Landsberg system}
\label{sec:reduced-ricci}

The components of the Riemann curvature of $F$ are given by
\begin{equation}\label{eq:Riemann}
 R^A{}_B
 =2G^A_{x^B}-y^CG^A_{x^Cy^B}
       +2G^CG^A_{y^Cy^B}-G^A_{y^C}G^C_{y^B},
 \qquad \operatorname{Ric}=R^A{}_A.
\end{equation}
The following proposition gives the Ricci scalar in terms
of the coefficient functions $N,U,W$ of the canonical spray and their derivatives. The formula is valid for every
smooth spray of the form \eqref{eq:spray}.

Put $K=sU+W$, $\ell=N-zK$ and
\begin{align}
 \mathfrak D&=N_z+2K-zK_z+(n-1)W+d^2U_s,
       \label{eq:reduced-divergence}\\
 \mathfrak H&=N_t+nU+rU_r+sU_s+\frac srW_r+W_s,
       \label{eq:base-divergence}\\
 \mathcal X&=z\partial_t+\frac sr\partial_r+\partial_s.
       \label{eq:base-transport}
\end{align}
Define the matrix
\begin{equation}\label{eq:derivative-block}
 M=\begin{pmatrix}
 N_z&2N-zN_z&dN_s\\
 K_z&2K-zK_z&d(K_s-U)\\
 dU_z&d(2U-zU_z)&W+d^2U_s
 \end{pmatrix}.
\end{equation}
By \eqref{eq:U}--\eqref{eq:N}, the entries of $M$
and the quantities defined above depend on $\phi$
and its partial derivatives. With this notation,
we obtain the following proposition.

\begin{proposition}\label{prop:reduced-ricci}
On $r>0$, $u>0$, $|s|<r$, the Ricci scalar of
\eqref{eq:spray} is
\begin{equation}\label{eq:general-Ricci}
 \operatorname{Ric}=u^2\Xi,
\end{equation}
where
\begin{equation}\label{eq:Ricci-residual}
 \begin{split}
 \Xi={}&2\mathfrak H-\mathcal X(\mathfrak D)
       +2\bigl(\ell\mathfrak D_z+d^2U\mathfrak D_s
                                      +K\mathfrak D\bigr)\\
       &-\operatorname{tr}(M^2)-(n-2)W^2.
 \end{split}
\end{equation}
\end{proposition}

\begin{proof}
Fix $(x,y)$ with $r>0$, $u>0$ and $|s|<r$. Since $e$ and $v/d$ are orthonormal, choose a Euclidean orthonormal basis of the spatial variables whose first two vectors are $e$ and $v/d$, where $v$ is defined in \eqref{eq:angular}. Differentiating the spray gives
\begin{align*}
 u^{-1}G^0_{y^0}&=N_z,\\
 u^{-1}G^0_{y^j}&=(2+\Psi)N e_j+N_sx^j,\\
 u^{-1}G^i_{y^0}&=U_zx^i+W_ze_i,\\
 u^{-1}G^i_{y^j}&=W\delta_{ij}
     +x^i\bigl((2+\Psi)U e_j+U_sx^j\bigr)\\
 &\quad+e_i\bigl((1+\Psi)W e_j+W_sx^j\bigr).
\end{align*}
Since $\bar x=se+v$, the matrix
$u^{-1}(G^A_{y^B})$ has the block $M$
on the time direction and the
first two spatial directions. On each of the
remaining $n-2$ spatial directions it is
multiplication by $W$. In particular,
\begin{equation}\label{eq:trace-derivatives}
 G^A_{y^A}=u\mathfrak D,\qquad
 G^A_{y^C}G^C_{y^A}
       =u^2\bigl(\operatorname{tr}(M^2)+(n-2)W^2\bigr).
\end{equation}
Moreover, the trace of the matrix square is
\begin{align*}
 \operatorname{tr}(M^2)={}&N_z^2+(2K-zK_z)^2+(W+d^2U_s)^2\\
 &+2(2N-zN_z)K_z+2d^2N_sU_z\\
 &+2d^2(K_s-U)(2U-zU_z).
\end{align*}

At fixed $y$, direct base differentiation gives
\[
 G^A_{x^A}=u^2\mathfrak H,\qquad
 y^C\partial_{x^C}(G^A_{y^A})
       =u^2\mathcal X(\mathfrak D).
\]
For the remaining term, use
\[
 \partial_{y^0}(u\mathfrak D)=\mathfrak D_z,\qquad
 \partial_{y^i}(u\mathfrak D)
   =e_i(\mathfrak D-s\mathfrak D_s-z\mathfrak D_z)
       +x^i\mathfrak D_s.
\]
Contracting with the spray yields
\[
 G^C\partial_{y^C}(G^A_{y^A})
 =u^2\bigl(\ell\mathfrak D_z+d^2U\mathfrak D_s
                                      +K\mathfrak D\bigr).
\]
Taking the trace in \eqref{eq:Riemann} and combining
these identities proves \eqref{eq:Ricci-residual}.
\end{proof}

\begin{theorem}\label{thm:ricci-flat-system}
Let $n\geq3$ and let $F=u\phi(t,r,s,z)$ satisfy
\eqref{eq:convex} on a reduced conic domain.
Define $N,U,W$ by \eqref{eq:U}--\eqref{eq:N}.
Then $F$ is a Ricci-flat Landsberg metric if
and only if
\begin{equation}\label{eq:coupled-system}
 \mathcal P=\mathcal Q=\mathcal R
 =\mathcal S=\mathcal T=\mathcal V=0,\qquad
 \Xi=0.
\end{equation}
In dimension four, every such metric satisfies
\eqref{eq:vacuum-expression}.
\end{theorem}

\begin{proof}
The first six equations are equivalent to $L=0$
by Theorem~\ref{thm:landsberg}. Since $u>0$,
Proposition~\ref{prop:reduced-ricci} makes the
last equation equivalent to $\operatorname{Ric}=0$.
When $n=3$, the mean Landsberg tensor
$\mathcal J_A=g^{BC}L_{BCA}$ vanishes, and
$\operatorname{Ric}=0$ also gives
$\operatorname{Ric}_{AB}=0$. Equation
\eqref{eq:vacuum-expression} follows.
\end{proof}

\begin{remark}
The metrics considered here have positive definite
fundamental tensors on their conic domains.
Equation~\eqref{eq:vacuum-expression} is considered
as a geometric equation on those domains. A spacetime
interpretation also requires a suitable signature
and a causal structure; see \cite{Pfeifer2019}.
Moreover, the Ricci-flat metrics constructed in
Section~\ref{sec:construction} have vanishing Riemann
curvature. They satisfy \eqref{eq:vacuum-expression} in
this formal geometric sense only, and we do not claim a
gravitational interpretation for them.
\end{remark}

The use of the canonical formulas in this theorem
includes the metrizability conditions. The functions
$N,U,W$ cannot be prescribed independently of
$\phi$. In the next section we construct a family of
solutions of \eqref{eq:coupled-system} with a common spray,
depending on an arbitrary function $\chi$ satisfying
\eqref{eq:chi}. The construction does not integrate the
system directly; the system is verified a posteriori in
Remark~\ref{rem:system-check}.

\section{A family of Ricci-flat conic unicorns}\label{sec:construction}
\subsection{A conic warped Landsberg metric}

We first consider a conic metric on the product $I\times Q$,
where $(Q,\gamma)$ is a Riemannian manifold.
The calculation also determines its canonical spray.
In Lemma~\ref{lem:seed} and its proof, the indices $a,b,c,d$
refer to coordinates on $Q$.

\begin{lemma}\label{lem:seed}
Let $(Q,\gamma)$ be a Riemannian manifold of dimension
$k\geq2$ with Riemannian spray $G_\gamma^a$, and let
$f:I\to(0,\infty)$ be smooth.
For $(t,\omega)\in I\times Q$ and
$(\tau,\eta)\in T_tI\times T_\omega Q$, put
\[
 q=\sqrt{\gamma_{ab}(\omega)\eta^a\eta^b}.
\]
On the open cone $\{q>0\}$, the function
\[
 H(t,\omega;\tau,\eta)
 =f(t)qJ(w),\qquad
 w=\frac{\tau}{f(t)q},
\]
is a strongly convex conic Landsberg metric. Its spray is
\begin{equation}\label{eq:seed-spray}
 G_H^0=-ff'q^2,\qquad
 G_H^a=G_\gamma^a+
                 \left(\frac{f'}f\tau+f'q\right)\eta^a.
\end{equation}
Moreover, $H$ is a Berwald metric if and only if $f$ is constant.
\end{lemma}

\begin{proof}
Put $\Delta(w)=(w+1)^2+1$. Differentiating $J$ gives
\begin{equation}\label{eq:J-identities}
 \frac{J'}J=\frac{w+2}{\Delta},\qquad
 J-wJ'=\frac{2J}{\Delta}>0,\qquad
 J''=\frac{2J}{\Delta^2}>0.
\end{equation}
Set $z_0=\tau/q$ and $\psi(t,z_0)=f(t)J(z_0/f(t))$, so that
$H=q\psi$ and $w=z_0/f$. Thus $H$ is a Finsler warped
product metric in the sense of \cite{Zheng2024}, and
\[
 \psi_t=f'(J-wJ'),\qquad
 \psi_{z_0}=J',\qquad
 \psi_{z_0z_0}=\frac{J''}{f},\qquad
 \psi_{tz_0}=-\frac{f'}f\,wJ''.
\]
Since $\psi-z_0\psi_{z_0}=f(J-wJ')>0$ and $\psi_{z_0z_0}>0$,
the metric $H$ is strongly convex on $q>0$ by
\cite[Lemma~2.2]{Zheng2024}. By the same lemma, its spray is
\[
 G_H^0=\Phi q^2,\qquad G_H^a=G_\gamma^a+\Psi q\eta^a,
\]
where, by \cite[(1.1)]{Zheng2024},
\[
 \Psi=\frac{z_0\psi_t}{2\psi}
      +\frac{\psi_{z_0}}{\psi}\,
       \frac{\psi_t-z_0\psi_{tz_0}}{2\psi_{z_0z_0}},
 \qquad
 \Phi=z_0\Psi-\frac{\psi_t-z_0\psi_{tz_0}}{2\psi_{z_0z_0}}.
\]
By \eqref{eq:J-identities},
\[
 \frac{\psi_t-z_0\psi_{tz_0}}{2\psi_{z_0z_0}}
 =\frac{ff'}2\left(w^2+\frac{J-wJ'}{J''}\right)
 =\frac{ff'}2(w^2+\Delta)=ff'(w^2+w+1),
\]
and therefore
\begin{align*}
 \Psi&=\frac{f'}\Delta\left[w+(w+2)(w^2+w+1)\right]=f'(w+1),\\
 \Phi&=fwf'(w+1)-ff'(w^2+w+1)=-ff'.
\end{align*}
Since $\Psi q=(f'/f)\tau+f'q$, this is \eqref{eq:seed-spray}.

In \eqref{eq:seed-spray}, all terms are quadratic in the
fiber coordinates except $f'q\eta^a$. Hence the only
Berwald components which may be nonzero are
\[
 \B^a{}_{bcd}
 =f'\frac{\partial^3(q\eta^a)}
 {\partial\eta^b\partial\eta^c\partial\eta^d}.
\]
Write $q_a=\partial q/\partial\eta^a$, so that
$q_a\eta^a=q$ and $H_{\eta^a}=f(J-wJ')q_a$.
Since $q^2$ is quadratic in $\eta$, its third derivatives
vanish, and
\begin{equation}\label{eq:radial-contraction}
 q_a\frac{\partial^3(q\eta^a)}
 {\partial\eta^b\partial\eta^c\partial\eta^d}
 =q q_{bcd}+q_bq_{cd}+q_cq_{bd}+q_dq_{bc}
 =\frac12\frac{\partial^3(q^2)}
 {\partial\eta^b\partial\eta^c\partial\eta^d}=0.
\end{equation}
Therefore
$L^H_{bcd}=-\frac H2H_{\eta^a}\B^a{}_{bcd}=0$,
and the components with a lower index $0$ vanish as well.
Hence $L^H=0$.

Finally, if $f$ is constant, then \eqref{eq:seed-spray}
is quadratic in $(\tau,\eta)$ and $H$ is Berwald.
Conversely, let $f'\neq0$ at some $t\in I$. At a point
of $\{t\}\times Q$, choose an orthonormal basis of the
tangent space of $Q$ and let $\eta(h)=(q_0,h,0,\ldots,0)$
with $q_0>0$, which is possible because $k\geq2$.
The second component of $q\eta$ is
$\sqrt{q_0^2+h^2}\,h=q_0h+h^3/(2q_0)+O(h^5)$, so at $h=0$
\[
 \B^2{}_{222}=\frac{3f'}{q_0}\neq0.
\]
Thus $H$ is not Berwald.
\end{proof}

\subsection{Homogeneous product metrizations}

The following proposition gives a homogeneous extension
of a conic Finsler metric by one radial variable.
When $\chi$ is even, $F^2$ is a function of $H^2$ and $\rho^2$,
and $F$ is a Minkowskian product, in the sense of Okada
\cite{Okada1982}, of $H$ and the Euclidean metric of the line.
For regular metrics, Okada proved that the Berwald connection
of a Minkowskian product is that of the product. The spray
is then the product spray \cite{HeLiBianZhang2023}, and the
product has vanishing Riemann curvature, respectively is
Ricci-flat, if and only if both factors have this property
\cite{GangopadhyayEtAl2026}. Since our metrics are conic and
$\chi$ need not be even, we include a direct proof.

\begin{proposition}\label{prop:composition}
Let $H$ be a strongly convex conic Finsler metric on
a manifold $M_0$. On $M_0\times I_0$, with $I_0\subset\R$ an
open interval, let $\rho$ be the
velocity of the second factor and let $\chi$ satisfy
\eqref{eq:chi}. Then
\[
 F=H\chi(\rho/H)
\]
is strongly convex on the product of the domain of
$H$ with all radial velocities. Its canonical spray
is $(G_H,0)$. If $H$ is Landsberg, so is $F$.
The Berwald tensor is the product extension of that of $H$.
\end{proposition}

\begin{proof}
Put $\Phi(h,\rho)=h\chi(\rho/h)$ and
$E(h,\rho)=\Phi(h,\rho)^2/2$. Write $v=\rho/h$.
We have
\[
 \Phi_h=\chi-v\chi'>0,\qquad
 D^2\Phi=\frac{\chi''}{h}(d\rho-v\,dh)^2.
\]
Thus
\[
 D^2E=d\Phi\otimes d\Phi
                  +\frac{\Phi\chi''}{h}(d\rho-v\,dh)^2
\]
is positive definite in the two variables $(h,\rho)$:
the two covectors are independent, their determinant
being $\chi>0$. Moreover $E_h=\Phi\Phi_h>0$.
For a fiber variation $(\zeta,\nu)$ on the product,
the fundamental tensor is
\begin{equation}\label{eq:composition-hessian}
 g_F((\zeta,\nu),(\zeta,\nu))
 =E_hD^2H(\zeta,\zeta)
  +D^2E\bigl((dH(\zeta),\nu),(dH(\zeta),\nu)\bigr).
\end{equation}
The first term is nonnegative and is positive on
$\ker dH$ away from zero; the second term is
positive unless $dH(\zeta)=\nu=0$. Hence $g_F$
is positive definite.

Along an affinely parametrized $H$-geodesic, with
parameter $\lambda$, $H$ is constant. Along the product spray,
$\rho$ is also constant. Therefore $E_h,E_\rho$
are constant, and
\[
 \frac d{d\lambda}E_{y^a}-E_{x^a}
    =E_h\left(\frac d{d\lambda}H_{y^a}-H_{x^a}\right)=0,
 \qquad \frac d{d\lambda}E_\rho=0.
\]
Here the index $a$ refers to coordinates on $M_0$.
The Euler--Lagrange equations for the length function
$H$ hold here because its speed is constant.
Strong convexity makes the energy equations
determine their spray uniquely. Thus it is $(G_H,0)$.

The third fiber derivatives of this spray vanish
whenever a lower index is radial, and otherwise
are exactly those of $G_H$. For the nonradial
indices,
\[
 L^F_{abc}
   =-\frac F2\Phi_h H_{y^d}\B_H^d{}_{abc}
   =\frac{F\Phi_h}{H}L^H_{abc}.
\]
This proves the remaining assertions.
\end{proof}

\begin{proof}[Proof of Theorem~\ref{thm:construction}]
Take $Q=\mathbb S^{n-1}$ with its unit round metric
and apply Lemma~\ref{lem:seed}. Add the independent
base coordinate $r$ and use
Proposition~\ref{prop:composition}. This gives a smooth
strongly convex conic Landsberg metric. Since $\rho$
and $q$ are invariant under the simultaneous action
of $O(n)$, the metric is cylindrically symmetric.
This proves part~\textup{(a)}. Substituting
\eqref{eq:radial-angular} into \eqref{eq:construction}
gives \eqref{eq:family-function}.

If $f$ is constant, the seed spray
\eqref{eq:seed-spray} is quadratic in the tangent
variables. If $f$ is not constant on $I$, there is
a point where $f'\ne0$, and Lemma~\ref{lem:seed}
gives a nonzero Berwald component there.
Proposition~\ref{prop:composition} preserves this
Berwald tensor. Hence $F$ is Berwald if and only
if $f$ is constant, proving part~\textup{(b)}.

We also record the spray in Cartesian spatial coordinates.
Let $\bar x=r\omega$ and put
\[
 \varpi=\frac{f'}f y^0+f'q.
\]
The product geodesic equations are
\[
 \ddot r=0,\qquad
 \nabla^\gamma_{\dot\omega}\dot\omega=-2\varpi\dot\omega.
\]
Since the round sphere has
$\ddot\omega=-q^2\omega-2\varpi\dot\omega$
in its Euclidean embedding, we obtain
\[
 \ddot{\bar x}
   =-rq^2\omega+2(\rho-r\varpi)\dot\omega,
 \qquad
 \dot\omega=\frac{\bar y-\rho\omega}{r}.
\]
Consequently,
\begin{align}
 G^0&=-ff'q^2,\nonumber\\
 G^i&=(\varpi-\rho/r)y^i
       +(q^2/2+\rho^2/r^2-\varpi\rho/r)x^i.
       \label{eq:cartesian-new}
\end{align}
Substituting $\rho=us/r$ and $q=ud/r^2$
gives \eqref{eq:spray} with
\begin{align}
 N&=-ff'\frac{d^2}{r^4},\label{eq:newN}\\
 U&=\frac{r^2+s^2}{2r^4}
       -\frac{f'}f\frac{sz}{r^2}-f'\frac{sd}{r^4},
       \label{eq:newU}\\
 W&=\frac{f'}f z+\frac{f'd-s}{r^2}.\label{eq:newW}
\end{align}

By Proposition~\ref{prop:ricci} below, Ricci-flatness
is equivalent to $f(t)=\sigma t+b$ with
$\sigma\in\{-1,1\}$. For these functions the Riemann curvature vanishes, so the flag curvature is zero.
Moreover, $f$ is not constant, and part~\textup{(b)}
shows that $F$ is not Berwald. This proves
part~\textup{(c)}. When $n=3$, the vanishing of
the Landsberg tensor and the Ricci scalar implies
\eqref{eq:vacuum-expression}.
\end{proof}

\subsection{Ricci-flat members}\label{sec:curvature}

All metrics obtained from a fixed $f$ in
Theorem~\ref{thm:construction} have the same
Riemann curvature, because they have the
same canonical spray. The Ricci-flat condition
can therefore be solved before choosing
the function $\chi$.

\begin{proposition}\label{prop:ricci}
Put $k=n-1$. For the family
\eqref{eq:construction},
\begin{equation}\label{eq:Ricci}
 \operatorname{Ric}
 =-k\frac{f''}{f}(y^0)^2-(k+1)f''y^0q
       +\bigl[(k-1)(1-(f')^2)-2ff''\bigr]q^2.
\end{equation}
On a connected base interval, the metric is Ricci-flat
if and only if
\begin{equation}\label{eq:flat-warp}
 f''=0,\qquad (f')^2=1.
\end{equation}
Equivalently, $f(t)=\sigma t+b$, where
$\sigma\in\{-1,1\}$ and $\sigma t+b>0$
on the base interval.
In this case the Riemann curvature vanishes and the
metric has zero flag curvature.
\end{proposition}

\begin{proof}
Use polar base coordinates $(t,r,\omega)$.
The radial component of the product spray is zero,
and the other components are
\eqref{eq:seed-spray}, with $\gamma$ the unit round
metric on $\mathbb S^k$.
Fix an angular base point, choose normal coordinates
for $\gamma$, and write $\tau=y^0$.
The terms depending on $f$ are
\[
 G^0=-ff'q^2,\qquad
 G^a=\left(\frac{f'}f\tau+f'q\right)\eta^a.
\]
At the chosen point, their fiber divergence is
\[
 \delta=k\frac{f'}f\tau+(k+1)f'q.
\]
The corresponding terms of the trace of \eqref{eq:Riemann} are
\begin{align*}
 2\partial_tG^0
    &=-2((f')^2+ff'')q^2,\\
 -\tau\partial_t\delta
    &=-k(f'/f)'\tau^2-(k+1)f''\tau q,\\
 2G^C\delta_{y^C}
    &=2(f')^2q^2+2(k+1)\frac{(f')^2}{f}\tau q,\\
 G^A_{y^C}G^C_{y^A}
    &=k(f'/f)^2\tau^2
       +2(k+1)\frac{(f')^2}{f}\tau q+(k-1)(f')^2q^2.
\end{align*}
Adding the first three, subtracting the fourth, adding
the round-sphere contribution $(k-1)q^2$ and using
$(f'/f)'+(f'/f)^2=f''/f$ proves \eqref{eq:Ricci}.
Since every $\tau\in\R$ is allowed and $q>0$,
the coefficient of $\tau^2$ first gives $f''=0$.
The coefficient of $q^2$ then gives $(f')^2=1$,
because $k\geq2$. Integrating $f''=0$ gives
$f(t)=\sigma t+b$, and the second equation
requires $\sigma=\pm1$. The converse follows
by substitution in \eqref{eq:Ricci}.

We also record the full curvature in the same frame.
Rotate the angular velocity to
$\eta=(q,0,\ldots,0)$.
In normal coordinates,
\[
 q_a=\eta^a/q,\qquad
 q_{ab}=(\delta_{ab}-q_aq_b)/q.
\]
Substitute these identities into \eqref{eq:Riemann}
and add the sphere term
$q^2\delta^a_b-\eta^a\eta^b$.
The block corresponding to $t$ and the angular
velocity direction is
\begin{equation}\label{eq:Riemann-block}
 \begin{pmatrix}
 -2ff''q^2&2ff''q\tau\\
 (f''/f)q(\tau+2fq)&-(f''/f)\tau(\tau+2fq)
 \end{pmatrix}.
\end{equation}
On each perpendicular angular direction it is
multiplication by
\begin{equation}\label{eq:Riemann-transverse}
 \Theta=(1-(f')^2)q^2-f''\tau q-(f''/f)\tau^2.
\end{equation}
All remaining mixed entries and the radial row
and column are zero.
Equations \eqref{eq:flat-warp} therefore give
$R^A{}_B=0$. The flag curvature is defined by
contracting this endomorphism with the
fundamental tensor, so it is also zero.
\end{proof}

\begin{remark}\label{rem:system-check}
The family \eqref{eq:construction} was not obtained by
integrating \eqref{eq:coupled-system}, but the system can be
checked directly. For the spray
\eqref{eq:newN}--\eqref{eq:newW} and arbitrary weights
$a,b,c,\phi_s$, a direct computation gives
\[
 \mathcal P=\mathcal Q=\mathcal R=\mathcal S=0,\qquad
 \mathcal T=\frac{3f'}{d^5}\bigl(b-sc-d^2\phi_s\bigr),\qquad
 \mathcal V=-\frac{f'}{d^3}\bigl(b-sc-d^2\phi_s\bigr).
\]
By \eqref{eq:weights}, $b-sc=d^2\phi_s$ for every $\phi$, so
\eqref{eq:landsberg-system} holds. Moreover,
Proposition~\ref{prop:reduced-ricci} applied to the same
spray gives
\[
 \Xi=-k\frac{f''}{f}z^2-(k+1)f''\frac{zd}{r^2}
   +\bigl[(k-1)(1-(f')^2)-2ff''\bigr]\frac{d^2}{r^4},
\]
which is \eqref{eq:Ricci} divided by $u^2$, since $y^0=uz$
and $q=ud/r^2$.
\end{remark}

For the non-Berwald property, let
\[
 p=\bar y-\frac{\langle\bar x,\bar y\rangle}{r^2}\bar x.
\]
Then $|p|=rq=ud/r$, and the only nonquadratic
part of the spatial spray
\eqref{eq:cartesian-new} is $(f'/r)|p|p$.
Choose
$\bar x=(r,0,\ldots,0)$ and
$\bar y=(\rho,p_2,0,\ldots,0)$ with $p_2>0$.
Direct differentiation gives
\begin{equation}\label{eq:nonzero-component}
 \B^3{}_{333}
   =\frac{3f'}{rp_2}=\frac{3f'}{ud}.
\end{equation}
It is nonzero when $f'\ne0$.
In particular, for $f(t)=t>0$ all the metrics in
Theorem~\ref{thm:construction} are conic unicorns.
This component also excludes local Minkowski
coordinates, despite the vanishing Riemann curvature.

\subsection{Relation to known unicorns}\label{sec:known}

The seed metric $H$ of Lemma~\ref{lem:seed} is not new.
We record its relation to the literature.

\begin{remark}\label{rem:known-seed}
\textup{(i)} Let $\alpha$ be the Riemannian warped product
metric $dt^2+f(t)^2\gamma$ on $I\times Q$ and let $\beta=dt$,
so that $\alpha^2=\tau^2+f^2q^2$ and $\|\beta\|_\alpha=1$.
Then
\[
 H=\sqrt{\alpha^2-\beta^2}\,
   J\!\left(\frac{\beta}{\sqrt{\alpha^2-\beta^2}}\right).
\]
Thus $H$ is an $(\alpha,\beta)$-metric defined away from
the line field $\R\beta^{\sharp_\alpha}$; compare the almost
regular Landsberg $(\alpha,\beta)$-metrics of Asanov and Shen
\cite{Asanov2006,Shen2009} and \cite[Remark~3]{Zheng2024}.

\textup{(ii)} In the notation of \cite{Zheng2024}, $H$ is the
Finsler warped product metric $\breve\alpha\,\breve\phi(t,s)$,
where, in this item only, $\breve\alpha=q$, $s=\tau/q$ and
$\breve\phi(t,s)=fJ(s/f)$.
By \eqref{eq:J-identities},
\[
 \frac{\breve\phi_s}{\breve\phi}=\frac{s+2f}{s^2+2fs+2f^2}.
\]
Hence $\breve\phi$ is the function of
\cite[Theorem~1.1, case~(2)]{Zheng2024} with constant $a=-1$,
with the same function $f$, and with $g=\log f+\log J(0)$.
For $Q=\mathbb S^{n-1}$, \cite[Theorem~1.2]{Zheng2024} states
that such a metric has zero flag curvature if and only if
$g'=c/f$ and $a=-\frac12-\frac1{2c^2}$ for a nonzero constant
$c$. For $a=-1$ and $g=\log f+\log J(0)$ this is $f'=c=\pm1$.
For the seed metric, the last assertion of
Proposition~\ref{prop:ricci} therefore agrees with
\cite{Zheng2024}. Proposition~\ref{prop:ricci} gives in
addition the Ricci scalar for an arbitrary function $f$.

\textup{(iii)} Let $f(t)=\sigma t+b$ with $\sigma\in\{-1,1\}$.
Condition \eqref{eq:flat-warp} says that the Riemannian
warped product $dt^2+f(t)^2\gamma$ on $I\times\mathbb S^{n-1}$
is flat. Indeed, $X=f(t)\omega$ identifies it with an open
subset of Euclidean $\R^n\setminus\{0\}$. Let $Y$ be the
velocity of $X$, and in this item only write
$R=|X|$, $u=|Y|$, $s=\langle X,Y\rangle/u$ and
$d=\sqrt{R^2-s^2}$. Then $H=u\,\tilde\phi(R,s)$ is spherically
symmetric, with
\[
 \tilde\phi(R,s)=\frac1R\sqrt{2R^2-s^2+2\sigma sd}\;
 \exp\!\left[\arctan\!\left(1+\frac{\sigma s}{d}\right)\right],
\]
and its spray is $G=uP\,Y+u^2Q\,X$ with
\[
 P=\frac{\sigma d}{R^2},\qquad
 Q=\frac{s^2}{2R^4}-\frac{\sigma sd}{R^4}-\frac1{2R^2}.
\]
This is the spray \cite[(2.5)]{Elgendi2026Spherical} with
$c_1=0$, $c_2=\sigma$, $c_0=R^{-4}$ and $c_3=-1/(2R^2)$,
which satisfies \cite[(3.6)]{Elgendi2026Spherical}. Hence the
Ricci-flat seed metrics are the members $c_1=0$, $c_2=\pm1$
of the family in \cite[Theorem~3.4]{Elgendi2026Spherical}.
In the coordinates $(X,r)$ the metrics of
Theorem~\ref{thm:construction}\textup{(c)} are
$F=H\chi(\rho/H)$ on an open subset of
$(\R^n\setminus\{0\})\times(r_0,r_1)$, and they do not depend
on $r$.
\end{remark}

\begin{remark}\label{rem:two-forms}
In the polar base coordinates $(t,r,\omega)$, consider the
Riemannian metric $\alpha^2=dt^2+dr^2+f(t)^2\gamma$ on $M$
and the one-forms $\beta_1=dt$ and $\beta_2=dr$, so that
$\alpha^2=\tau^2+\rho^2+f^2q^2$, $\beta_1=\tau$ and
$\beta_2=\rho$. Then
\[
 H=\sqrt{\alpha^2-\beta_1^2-\beta_2^2}\;
   J\!\left(\frac{\beta_1}
   {\sqrt{\alpha^2-\beta_1^2-\beta_2^2}}\right),
 \qquad
 F=H\chi\left(\frac{\beta_2}{H}\right).
\]
Thus the seed $H$ depends only on $\alpha$ and $\beta_1$,
while $F$ also depends on $\beta_2$, through the function
$\chi$. We do not discuss here whether some other choice of a
Riemannian metric and a single one-form represents $F$ as a
general $(\alpha,\beta)$-metric in the sense of
\cite{YuZhu2011}.
\end{remark}

\section{Explicit conic unicorn solutions}\label{sec:examples}

Take $I\subset(0,\infty)$ and $f(t)=t$.
For convenience put
\begin{equation}\label{eq:h-explicit}
 h_0=\frac{td}{r^2}J\left(\frac{zr^2}{td}\right),\qquad
 h_0^2=
 \left[\left(z+\frac{td}{r^2}\right)^2
                      +\frac{t^2d^2}{r^4}\right]
 \exp\left[2\arctan\left(1+\frac{zr^2}{td}\right)\right].
\end{equation}
Every example below is defined on
$\mathcal A=\{u>0,\ |s|<r\}$ and has the canonical
spray
\begin{align}
 N&=-t\frac{r^2-s^2}{r^4},\nonumber\\
 U&=\frac{r^2+s^2}{2r^4}
       -\frac{sz}{tr^2}
       -\frac{s\sqrt{r^2-s^2}}{r^4},
       \label{eq:flat-spray}\\
 W&=\frac zt+\frac{\sqrt{r^2-s^2}-s}{r^2}.\nonumber
\end{align}
Proposition~\ref{prop:ricci} gives vanishing flag
and Ricci curvatures, while
\eqref{eq:nonzero-component} proves that the
Berwald curvature is nonzero.

\begin{example}\label{ex:basic-new}
Taking $\chi(v)=\sqrt{1+v^2}$ gives
\begin{equation}\label{eq:basic-new}
 F_0=u\sqrt{h_0^2+\frac{s^2}{r^2}}
     =\sqrt{H^2+\rho^2}.
\end{equation}
Its strong convexity follows either from
Theorem~\ref{thm:construction} or from
$F_0^2=H^2+\rho^2$: in polar coordinates,
its energy Hessian is the positive definite
product of the fundamental tensor of $H$
with the one-dimensional Euclidean tensor.
\end{example}

\begin{example}\label{ex:coupled-new}
For $\varepsilon\geq0$ and $\mu>0$, consider
\begin{equation}\label{eq:coupled-new}
 F_{\varepsilon,\mu}
   =u\left(\sqrt{h_0^2+\frac{s^2}{r^2}}
         +\varepsilon\sqrt{h_0^2+\frac{\mu s^2}{r^2}}\right).
\end{equation}
The function $\chi_{\varepsilon,\mu}$ satisfies
\begin{align*}
 \chi-v\chi'
   &=\frac1{\sqrt{1+v^2}}
          +\frac{\varepsilon}{\sqrt{1+\mu v^2}}>0,\\
 \chi''
   &=\frac1{(1+v^2)^{3/2}}
          +\frac{\varepsilon\mu}{(1+\mu v^2)^{3/2}}>0.
\end{align*}
Thus these are strongly convex conic unicorns.
The choice $\varepsilon=1$, $\mu=4$ is a
concrete instance. Its ratio to $F_0$ is $2$
at $\rho=0$ and tends to $3$ as $|\rho|/H$
tends to infinity, so it is not a
base-dependent multiple of $F_0$.
\end{example}

\begin{example}\label{ex:atan-new}
Let $\kappa>1/2$ and set
\begin{equation}\label{eq:atan-new}
 F_\kappa=u\left[
   \kappa h_0+\frac{s}{2r}
                   \arctan\left(\frac{s}{rh_0}\right)\right]
 =\kappa H+\frac{\rho}{2}\arctan(\rho/H).
\end{equation}
Here $\chi_\kappa(v)=\kappa+\tfrac12v\arctan v$,
and
\[
 \chi_\kappa''=\frac1{(1+v^2)^2}>0,\qquad
 \chi_\kappa-v\chi_\kappa'
    =\kappa-\frac{v^2}{2(1+v^2)}>\kappa-\tfrac12>0.
\]
The function $\chi_\kappa$ is positive because
$v\arctan v\geq0$. Hence \eqref{eq:atan-new}
is another strongly convex Ricci-flat conic
unicorn.
\end{example}

For $n=3$, every example above satisfies the
vacuum equation \eqref{eq:vacuum-expression}.
Indeed, its Landsberg tensor and its Ricci scalar
vanish, so $\operatorname{Ric}_{AB}=0$ as well.

\begin{remark}\label{rem:common-spray}
For a fixed $f$, all functions $\chi$ satisfying
\eqref{eq:chi} determine the same
canonical spray. In particular, they have the same
affinely parametrized geodesics.
\end{remark}

\appendix
\section{Components of the Landsberg tensor}\label{app:landsberg-components}

We prove Theorem~\ref{thm:landsberg} using the convention
\eqref{eq:curvatures} and compute all tensor components.
In this appendix $\tau$, $\xi$, $\eta$ denote parameters of
a fiber variation and $A$, $B$, $C$ also denote linear and
quadratic forms of a variation; they are unrelated to the
variables of Section~\ref{sec:construction}.
The three lower indices are symmetric. Homogeneity of
$G^D$ implies
\begin{equation}\label{eq:homogeneity}
 \B^D{}_{ABC}y^C=0,\qquad L_{ABC}y^C=0.
\end{equation}
Indeed, differentiating
$y^AG^D_{y^A}=2G^D$ twice yields the first identity.

For a smooth expression $\mathcal H=\mathcal H(s,z,e)$, temporarily
regard $s,z,e$ as independent variables and put
\begin{align}
 \D_0&=\partial_z,\nonumber\\
 \D_i&=x^i\partial_s+e_i\Psi
                  +h_{ij}\partial_{e_j},\label{eq:Doperators}\\
 \mathcal O_A^{(m)}&=\D_A+me_A,\qquad e_0=0.\nonumber
\end{align}
The $e$ derivative in this formula is tangential to
the unit sphere. The chain rule gives
\begin{equation}\label{eq:chain}
 \partial_{y^A}(u^m\mathcal H)=u^{m-1}\mathcal O_A^{(m)}\mathcal H.
\end{equation}
Consequently, if $\mathcal H^0=N$ and $\mathcal H^i=Ux^i+We_i$, then
\begin{equation}\label{eq:Berwald-operator}
 \B^D{}_{ABC}
  =u^{-1}\widehat B^D{}_{ABC},\qquad
 \widehat B^D{}_{ABC}
  =\mathcal O_C^{(0)}\mathcal O_B^{(1)}
                              \mathcal O_A^{(2)}\mathcal H^D.
\end{equation}
This formula specifies every component of the Berwald
curvature, including the derivatives of the factors $e_i$.

It is convenient to normalize the Landsberg tensor by
\begin{equation}\label{eq:normalized}
 \overline L_{ABC}=-\frac2\phi L_{ABC}
   =\phi_z\widehat B^0{}_{ABC}
       +(\phi_sx^i+\Omega e_i)\widehat B^i{}_{ABC}.
\end{equation}
The coefficients multiplying $\widehat B$ in
\eqref{eq:normalized} are not differentiated.

\begin{proposition}\label{prop:components}
With the notation of \eqref{eq:weights}--\eqref{eq:V}
and \eqref{eq:angular}, the components of
$\overline L$ are
\begin{align}
 \overline L_{000}={}&\mathcal P,\label{eq:L000}\\
 \overline L_{00j}={}&\mathcal Qv_j-z\mathcal Pe_j,
       \label{eq:L00j}\\
 \overline L_{0jk}={}&\mathcal Rv_jv_k+\mathcal Sh_{jk}
   -z\mathcal Q(e_jv_k+e_kv_j)
   +z^2\mathcal Pe_je_k,\label{eq:L0jk}\\
 \overline L_{jkl}={}&\mathcal Tv_jv_kv_l
   +\mathcal V(v_jh_{kl}+v_kh_{jl}+v_lh_{jk})\nonumber\\
 &-z\mathcal R(e_jv_kv_l+e_kv_jv_l+e_lv_jv_k)\nonumber\\
 &-z\mathcal S(e_jh_{kl}+e_kh_{jl}+e_lh_{jk})\nonumber\\
 &+z^2\mathcal Q(e_je_kv_l+e_je_lv_k+e_ke_lv_j)
   -z^3\mathcal Pe_je_ke_l.\label{eq:Ljkl}
\end{align}
\end{proposition}

\begin{proof}
Fix a base point and a direction with $d>0$.
By homogeneity we may normalize $u=1$.
Rotate the spatial coordinates so that
\begin{equation}\label{eq:adapted}
 e=(1,0,\ldots,0),\qquad
 \bar x=(s,d,0,\ldots,0).
\end{equation}
We first compute on a complement to the radial line
$\R y$. Consider the fiber variation
\[
 y(\tau,\xi,\eta)=(z+\tau,1,\xi,\eta,0,\ldots,0),
\]
and set
\[
 \nu=\sqrt{1+\xi^2+\eta^2},\qquad
 s'=\frac{s+d\xi}{\nu},\qquad
 z'=\frac{z+\tau}{\nu}.
\]
Freeze the covector $F_{y^D}$ at the original direction.
Its contraction with the varied spray is
\begin{equation}\label{eq:frozen}
 \mathcal G(\tau,\xi,\eta)
 =\nu^2[aN(s',z')+bU(s',z')]
          +\nu(c+d\phi_s\xi)W(s',z').
\end{equation}
All base variables and frozen weights are suppressed.
Third derivatives of $\mathcal G$ at zero are the corresponding
components of \eqref{eq:normalized}.

We give the expansion needed for these derivatives.
Write $\varkappa=\xi^2+\eta^2$. Up to total degree three,
\begin{align*}
 \nu&=1+\tfrac12\varkappa+O(4),\\
 s'-s&=d\xi-\tfrac{s}{2}\varkappa-\tfrac d2\xi\varkappa+O(4),\\
 z'-z&=\tau-\tfrac z2\varkappa-\tfrac12\tau\varkappa+O(4).
\end{align*}
For each $\theta=N,U,W$, substitute these expressions into
\[
 \theta(s',z')=\sum_{i+j\leq3}
   \frac{\theta_{s^iz^j}}{i!\,j!}(s'-s)^i(z'-z)^j+O(4).
\]
Collecting the terms of degree three in
\eqref{eq:frozen} gives
\begin{align}
 6[\mathcal G]_3={}&\mathcal P\tau^3
   +3d\mathcal Q\tau^2\xi
   +3d^2\mathcal R\tau\xi^2
   +d^3\mathcal T\xi^3\nonumber\\
 &+3\mathcal S\tau(\xi^2+\eta^2)
   +3d\mathcal V\xi(\xi^2+\eta^2).\label{eq:cubic-adapted}
\end{align}
Here $[\mathcal G]_3$ denotes the homogeneous cubic part.
For instance, the $\tau^2\xi$ term contains
$d(aN_{szz}+bU_{szz}+cW_{szz}+\phi_sW_{zz})/2$.
The $\tau\eta^2$ term contains
\[
 \frac12\bigl[
  a(N_z-sN_{sz}-zN_{zz})
  +b(U_z-sU_{sz}-zU_{zz})
  -c(sW_{sz}+zW_{zz})\bigr],
\]
which explains both the extra term in $\mathcal Q$
and the operator in $\mathcal S$. The $\xi\eta^2$
term gives $\mathcal V$ in the same expansion.
In particular,
\begin{align}
 \overline L_{000}&=\mathcal P,&
 \overline L_{002}&=d\mathcal Q,\nonumber\\
 \overline L_{022}&=d^2\mathcal R+\mathcal S,&
 \overline L_{222}&=d^3\mathcal T+3d\mathcal V,
       \label{eq:six-components}\\
 \overline L_{033}&=\mathcal S,&
 \overline L_{233}&=d\mathcal V.\nonumber
\end{align}

To recover the full tensor, let
$\zeta=(\zeta^0,\bar\zeta)$ be any fiber variation and
define
\[
 A(\zeta)=\zeta^0-z\ip{e}{\bar\zeta},\quad
 B(\zeta)=\ip{v}{\bar\zeta},\quad
 C(\zeta)=|\bar\zeta|^2-\ip{e}{\bar\zeta}^2.
\]
The stabilizer of $e,\bar x$ acts as $O(n-2)$ on
their common perpendicular space. A scalar homogeneous
cubic invariant under this group, on the complement
spanned by directions $0,2,\ldots,n$, is a cubic
in the first two variables plus a linear function of
those variables times the squared transverse norm.
There are no odd invariant transverse terms.
This remains true for $n=3$, when the group is $O(1)$.
Thus \eqref{eq:cubic-adapted} determines the invariant
cubic on that complement.

For a general variation, subtract
$\ip{e}{\bar\zeta}y$ to reach the complement.
Equation \eqref{eq:homogeneity} shows that this does
not change its value. Therefore
\begin{align}
 \overline L(\zeta,\zeta,\zeta)
  ={}&\mathcal PA^3+3\mathcal QA^2B
        +3\mathcal RAB^2+\mathcal TB^3\nonumber\\
     &+3\mathcal SAC+3\mathcal VBC.\label{eq:angular-cubic}
\end{align}
Expanding \eqref{eq:angular-cubic} in the components
of $\zeta$ gives \eqref{eq:L000}--\eqref{eq:Ljkl}.
\end{proof}

\begin{proof}[Proof of Theorem~\ref{thm:landsberg}]
If the six residuals vanish, Proposition~\ref{prop:components}
gives $L=0$. Conversely, assume $L=0$ and use
the frame \eqref{eq:adapted}. Since $n\geq3$,
the components $\overline L_{033}$ and
$\overline L_{233}$ exist. They first give
$\mathcal S=\mathcal V=0$, because $d>0$.
The other four components in
\eqref{eq:six-components} then give
$\mathcal P=\mathcal Q=\mathcal R=\mathcal T=0$.
The reduced directions are dense in every full slit
tangent bundle neighborhood. Continuity gives the
last assertion.
\end{proof}

\begin{remark}
The decomposition \eqref{eq:angular-cubic} uses
cylindrical invariance and radial annihilation.
It is not a decomposition of an arbitrary symmetric
tensor of order three. In spatial dimension $n=2$,
the transverse direction $3$ is absent. The calculation
then gives four necessary and sufficient equations:
\[
 \mathcal P=\mathcal Q=0,\qquad
 d^2\mathcal R+\mathcal S=0,\qquad
 d^2\mathcal T+3\mathcal V=0.
\]
\end{remark}

\begin{remark}\label{rem:linear-weights}
With the spray fixed, \eqref{eq:landsberg-system}
is linear in $(a,b,c,\phi_s)$. These four weights
are not independent. For example,
\[
 b-sc=(r^2-s^2)\phi_s,\qquad c+za=\phi,
 \qquad a_s=(\phi_s)_z.
\]
Moreover, the spray itself is determined by $\phi$
through \eqref{eq:U}--\eqref{eq:N}. Solving the
pointwise linear equations for the weights therefore
does not by itself integrate the Landsberg system.
\end{remark}

\bibliographystyle{abbrvnat}
\bibliography{main}

\end{document}